\documentclass[10pt]{article}
\usepackage[OT2,T1]{fontenc}
\usepackage{amssymb,amsfonts,amsmath,amsthm,amscd}
\usepackage{relsize}
\usepackage{authblk}
\usepackage[margin=2.8cm]{geometry}
\usepackage{bigstrut}
\usepackage{mathtools}
\usepackage{titlefoot}
\usepackage{cite}
\usepackage{xcolor}
\usepackage[inline]{enumitem}
\usepackage[hidelinks]{hyperref}
\usepackage{orcidlink}

\DeclareMathOperator{\ad}{ad}

\DeclareMathOperator{\diag}{diag}
\DeclareMathOperator{\ddim}{ddim}
\DeclareMathOperator{\dind}{dind}

\DeclareMathOperator{\LL}{span}
\DeclareMathOperator{\im}{Im}
\DeclareMathOperator{\re}{Re}

\def\RR{\mathbb{R}}

\def\ZZ{\mathcal{Z}}

\def\t{\mathsmaller{T}}

\def\hn{\mathfrak{h}_{2n+1}}
\def\Hn{H_{2n+1}}

\def\DD{\mathcal{D}}

\newtheorem{theorem}{{Theorem}}[section]
\newtheorem{proposition}{{Proposition}}[section]
\newtheorem{corollary}{{Corollary}}[section]
\theoremstyle{definition}
\newtheorem{remark}{{Remark}}[section]

\newtheorem{examplex}{Example}[section]
\newenvironment{example}
  {\pushQED{\qed}\examplex}
  {\popQED\endexamplex}

\title{Integrability of Sub-Riemannian LR Geodesic Flows on Heisenberg Groups with General Metrics}
\author{Tijana \v{S}ukilovi\'{c}\orcidlink{0000-0001-6371-3081}}
\affil{\small{University of Belgrade, Faculty of Mathematics, Belgrade, Serbia}}
\date{\today}

\begin{document}
\allowdisplaybreaks

\maketitle\unmarkedfntext{2020 \emph{Mathematics Subject Classification}. 53C17, 22E25, 37J35\\ 
\indent\phantom{K}\emph{Key words and phrases}: Sub-Riemannian geometry, Heisenberg groups,
LR systems, Hamiltonian systems, Liouville integrability,
superintegrability, quadratic first integrals.}

\begin{abstract}
We study sub-Riemannian LR geodesic flows on Heisenberg
groups associated with arbitrary left-invariant Riemannian metrics and right-invariant contact distributions. We prove Liouville integrability of these flows in arbitrary dimension, thereby extending the previously known integrability results for the standard metric. By reducing the Hamiltonian system with respect to the central momentum, we explicitly construct a complete family of first integrals in involution that are polynomial of degree at most two in the momenta. The construction applies to both pairwise distinct metric parameters and parameters with arbitrary multiplicities. Moreover, we establish superintegrability whenever at least one of the metric parameters has multiplicity at least three and obtain a lower bound on the number of functionally independent first integrals in terms of these multiplicities.
\end{abstract}

\section*{Introduction}

Nilpotent Lie groups play a prominent role in sub-Riemannian geometry, particularly through their appearance as metric tangent cones at regular points of sub-Riemannian manifolds (see, e.g.,~\cite{Mont2002,ABB}). Among them, the Heisenberg groups are fundamental examples of non-Riemannian sub-Riemannian spaces and provide a natural setting for the study of geodesic flows. The integrability of such flows on Lie groups and homogeneous spaces has been investigated in various geometric settings (see, e.g.,~\cite{BB,BJ3,JSV,Ju,Sac}).

A particular class of sub-Riemannian structures on Lie groups is obtained by restricting a left-invariant Riemannian metric to a right-invariant distribution. Following the terminology of nonholonomic mechanics (see, e.g.,~\cite{VV1998,FedJov}), we refer to these structures as LR structures. The integrability of their geodesic flows has received considerably less attention than that of their LL
counterparts. Integrable examples of sub-Riemannian LR geodesic flows have been studied on low-dimensional Lie groups (see, e.g.,~\cite{Maz,AB}).

In~\cite{PS1}, motivated by the results of~\cite{Taim1997}, the integrability of sub-Riemannian LR geodesic flows on Heisenberg groups of arbitrary dimension was established for the standard left-invariant Riemannian metric. This result was subsequently extended to arbitrary
left-invariant Riemannian metrics on the five-dimensional Heisenberg group in~\cite{PS2}, leaving open the question of integrability for general metrics in higher dimensions.

In the present paper, we resolve this question by proving that sub-Riemannian LR geodesic flows associated with a left-invariant Riemannian metric and a right-invariant contact distribution on the $(2n+1)$-dimensional Heisenberg group are Liouville integrable for any choice of the metric and any $n\geq 1$. We explicitly construct a complete set of first integrals in involution that are polynomial of degree at most two in the momenta. Moreover, we establish superintegrability whenever at least one of the metric parameters has multiplicity at least three and obtain a lower bound on the number
of functionally independent first integrals in terms of these multiplicities

\section{Sub-Riemannian LR structures and Hamiltonian reduction}

Following~\cite{PS1,PS2}, we briefly recall the geometric setting and derive the reduced Hamiltonian system.

Let $\Hn$ be the $(2n+1)$-dimensional Heisenberg group,
realized as the two-step nilpotent Lie group of matrices
\begin{align*}
  \begin{pmatrix}
    1 & x^\t & z\\
    0 & E & y\\
    0 & 0 & 1
  \end{pmatrix},
  \qquad x,y\in\RR^n,\quad z\in\RR,
\end{align*}
where $E$ denotes the $n\times n$ identity matrix.
We use the corresponding global coordinates $(x,y,z)$
on $\Hn$.

The Lie algebra $\hn$ decomposes as
$\hn=\RR^{2n}\oplus\ZZ$, where
$\ZZ=\RR\langle\xi\rangle$ is both its centre and its
commutator subalgebra. In the standard basis
$\{e_1,\ldots,e_n,f_1,\ldots,f_n,\xi\}$ of $\hn$,
the only non-zero Lie brackets (up to skew-symmetry)
are given by $[e_i,f_i]=\xi$,  $i=1,\ldots,n$.

We identify $\RR^{2n}$ with $\LL\{e_1,\ldots,e_n,f_1,\ldots,f_n\}$ and equip it with the standard symplectic form
$\omega(u,v)=u^\t Jv$, where
\begin{align*}
  J=J_{2n}=
  \begin{pmatrix}
    0 & -E\\
    E & 0
  \end{pmatrix}.
\end{align*}

The classification of left-invariant Riemannian metrics
on $\Hn$ was obtained in~\cite{Vuk2015}. Up to an
automorphism of $\hn$, any such metric is represented
in the above basis by a matrix of the form
\begin{align}\label{eq:Riem}
  g^{\sigma,\tau}=
  \begin{pmatrix}
    D(\sigma) & 0 & 0\\
    0 & D(\sigma) & 0\\
    0 & 0 & \tau
  \end{pmatrix},
  \qquad \tau>0,
\end{align}
where $D(\sigma)=\diag(\sigma_1,\ldots,\sigma_n)$, $\sigma_1\geq\ldots\geq\sigma_n=1$.

Let $\DD_0=\LL\{e_1,\ldots,e_n,f_1,\ldots,f_n\}$
be the fixed complement of the centre in $\hn$.
Since $\ad_u(v)=-\omega(u,v)\xi$ for $u,v\in\DD_0$,
the adjoint action of $\Hn$ is transitive on the
complements of the centre. Moreover, left translations
preserve any left-invariant Riemannian metric and
transform right-invariant distributions according to
the adjoint action. Hence, without loss of generality,
we may assume that the metric is of the
form~\eqref{eq:Riem} and the distribution is given by
 $\DD_R(g)=R_{g*}\DD_0$,  $g\in\Hn$,
where $R_g$ denotes the right translation by $g$.

The corresponding sub-Riemannian LR structure is
$(\DD_R,g_R)$, where  $g_R=g^{\sigma,\tau}|_{\DD_R}$.
Note that the induced sub-Riemannian metric $g_R$ is,
in general, neither left- nor right-invariant.

In the global coordinates $(x,y,z)$ introduced above,
the distribution $\DD_R$ is spanned by the
right-invariant vector fields
\begin{align}\label{eq:rfields}
  X_k^R=\frac{\partial}{\partial x_k}
       +y_k\frac{\partial}{\partial z},
  \qquad
  Y_k^R=\frac{\partial}{\partial y_k},
  \qquad k=1,\ldots,n.
\end{align}

For convenience, we introduce the notation
  $S_\sigma=\diag(D(\sigma),D(\sigma))$,
and $ q=(x,y)\in\RR^{2n}$.
The left-invariant vector fields corresponding to
$e_k,f_k$ and $\xi$ are given by
\begin{align*}
  X_k^L=\frac{\partial}{\partial x_k},
  \quad
  Y_k^L=\frac{\partial}{\partial y_k}
       +x_k\frac{\partial}{\partial z},
  \quad
  Z=\frac{\partial}{\partial z}.
\end{align*}
Since
\begin{align*}
  X_k^R=X_k^L+y_kZ,\quad
  Y_k^R=Y_k^L-x_kZ,
\end{align*}
the matrix of the induced metric $g_R$ with respect
to the frame
$\{X_1^R,\ldots,X_n^R,Y_1^R,\ldots,Y_n^R\}$
takes the form
  $G_R(q)=S_\sigma+\tau(Jq)(Jq)^\t$.
Since $S_\sigma$ commutes with $J$, the corresponding
cometric matrix is given by
\begin{align}\label{eq:GRinv}
  G_R(q)^{-1}
  =S_\sigma^{-1}
  -\frac{\tau}
  {1+\tau\langle S_\sigma^{-1}q,q\rangle}
  (S_\sigma^{-1}Jq)(S_\sigma^{-1}Jq)^\t,
\end{align}
where $\langle\cdot,\cdot\rangle$ denotes the standard
inner product on $\RR^{2n}$.

Let $(q,z,\bar\lambda,\lambda_{2n+1})$ be the
canonical coordinates on $T^*\Hn$, where
$\bar\lambda=(\lambda_1,\ldots,\lambda_{2n})$.
The restriction of a covector $\lambda$ to the
distribution $\DD_R$, expressed in the frame
\eqref{eq:rfields}, is represented by the vector
\begin{align}\label{eq:mu}
  \mu=\bar\lambda+\lambda_{2n+1}(y,0).
\end{align}
Using~\eqref{eq:GRinv}, the sub-Riemannian Hamiltonian
$H=\frac{1}{2}\mu^\t G_R(q)^{-1}\mu$ takes the form
\begin{align}\label{eq:HamR}
  H=\frac{1}{2}\left(
  \langle S_\sigma^{-1}\mu,\mu\rangle
  -\frac{\tau}
  {1+\tau\langle S_\sigma^{-1}q,q\rangle}
  \omega(S_\sigma^{-1}q,\mu)^2
  \right).
\end{align}
This is a compact representation of the Hamiltonian derived in~\cite{PS1}.
Since $\DD_R$ is a contact distribution, there are no nontrivial abnormal extremals (see, e.g.~\cite{ABB}), and the sub-Riemannian geodesic flow is governed by the Hamiltonian~\eqref{eq:HamR}.

The Hamiltonian~\eqref{eq:HamR} is independent of the
central coordinate $z$. Hence, $\lambda_{2n+1}$ is
a first integral, and we can perform symplectic
reduction with respect to translations in $z$.

\begin{proposition}\label{prop:rightR}
The symplectic reduction of the Hamiltonian system associated with~\eqref{eq:HamR} at the momentum level $\lambda_{2n+1}=C$ yields a Hamiltonian system on $\RR^{4n}$ with coordinates $(q,p)$, where
  $p=\mu|_{\lambda_{2n+1}=C}$, and Hamiltonian 
  \begin{align}\label{eq:Hc}
    H_C(q,p)=\frac12\left(\langle S_\sigma^{-1}p,p\rangle
    -\frac{\tau}{1+\tau\langle S_\sigma^{-1}q,q\rangle}    \omega(S_\sigma^{-1}q,p)^2\right).
  \end{align}
  The corresponding Poisson bracket is determined by
  the fundamental relations
  \begin{align}\label{eq:PBred}
    \{q_i,q_j\}_C&=0,\qquad
    \{q_i,p_j\}_C=\delta_{ij},\qquad
    \{p_i,p_j\}_C=-CJ_{ij},
  \end{align}
  for $i,j=1,\ldots,2n$.
\end{proposition}

\begin{proof}
  The quotient of the momentum level $\lambda_{2n+1}=C$
  by translations in $z$ is naturally identified with
  $T^*\RR^{2n}$, with canonical coordinates
  $(q,\bar\lambda)$.

  Since $p$ is the restriction of $\mu$ to the momentum
level $\lambda_{2n+1}=C$, the expression~\eqref{eq:Hc}
follows directly from~\eqref{eq:HamR}. 
By~\eqref{eq:mu}, the momentum variables $p$ are given by
\begin{align}\label{eq:l2p}
  p_k=\lambda_k+Cy_k,\qquad
  p_{k+n}=\lambda_{k+n},\qquad k=1,\ldots,n.
\end{align}
This change of momentum variables preserves the canonical position-momentum brackets and introduces the non-zero brackets
  \begin{align*}
    \{p_k,p_{j+n}\}_C=C\delta_{kj},
    \qquad k,j=1,\ldots,n,
  \end{align*}
  yielding the Poisson structure~\eqref{eq:PBred}.
\end{proof}

Setting
\begin{align*}
  B(q,p)=
  \frac{\tau\,\omega(p,S_\sigma^{-1}q)}
  {1+\tau\langle S_\sigma^{-1}q,q\rangle},
\end{align*}
we obtain the reduced Hamiltonian equations
\begin{align}\label{eq:HameqR}
  \begin{split}
    \dot q&=S_\sigma^{-1}(p-B(q,p)Jq),\\
    \dot p&=-(C+B(q,p))JS_\sigma^{-1}
    (p-B(q,p)Jq).
  \end{split}
\end{align}

\section{Integrability of the reduced Hamiltonian system}

In this section, we establish the Liouville integrability of the reduced Hamiltonian system~\eqref{eq:HameqR} by constructing $2n$ functionally independent first integrals in involution that are polynomial of degree
at most two in the momenta.

We recall the notion of noncommutative integrability
(see, e.g.,~\cite{MF,BJ1}). Let $\mathcal{F}$ be a Poisson algebra of first integrals of a Hamiltonian system on a $2m$-dimensional symplectic manifold $(M,\Omega)$. For $x\in M$, consider the subspace $F_x=\LL\{df(x)\mid f\in\mathcal{F}\}\subset T_x^*M$ and the restriction of the Poisson tensor $\Pi$ to $F_x$. The differential dimension and differential index of $\mathcal{F}$ are defined, respectively, as
\begin{align*}
  \ddim\,\mathcal{F}=\dim F_x,\qquad
  \dind\,\mathcal{F}
  =\dim\ker(\Pi_x|_{F_x\times F_x}),
\end{align*}
at generic points of $M$.

The algebra $\mathcal{F}$ is called complete if
  $\ddim\,\mathcal{F}+\dind\,\mathcal{F}=2m$.
A Hamiltonian system admitting a complete Poisson algebra of first integrals is said to be integrable in the noncommutative sense. In particular, a Hamiltonian system is Liouville integrable if it admits a complete commutative algebra of first integrals, i.e., an algebra $\mathcal{F}$ satisfying $\ddim\,\mathcal{F}=\dind\,\mathcal{F}=m$.

We begin by constructing first integrals of the reduced
Hamiltonian system without imposing any restrictions
on the multiplicities of the parameters
$\sigma_1,\ldots,\sigma_n$.

It follows directly from~\eqref{eq:HameqR} that
\begin{align*}
  \{x_k^2+y_k^2, H_C\}_C
  &=\frac{2}{\sigma_k}(x_kp_k+y_kp_{n+k}),\\
  \{x_kp_{n+k}-y_kp_k, H_C\}_C
  &=-\frac{C}{\sigma_k}(x_kp_k+y_kp_{n+k}).
\end{align*}
Consequently, the functions
\begin{align}\label{eq:linear}
  I_k=x_kp_{n+k}-y_kp_k
  +\frac{C}{2}(x_k^2+y_k^2),
  \qquad k=1,\ldots,n,
\end{align}
are first integrals of the reduced Hamiltonian system.

To construct quadratic first integrals, we introduce the complex variables
\begin{align}\label{eq:complex}
  z_k=x_k+iy_k,\quad
  u_k=\left(p_k-\frac{C}{2}y_k\right)
  +i\left(p_{k+n}+\frac{C}{2}x_k\right).
\end{align}
In these variables, the first integrals~\eqref{eq:linear}
are given by $I_k=\im(\bar z_k u_k)$, while the
Hamiltonian equations~\eqref{eq:HameqR} take the form
\begin{align}\label{eq:complexHam}
  \dot z_k=\frac{1}{\sigma_k}(u_k-iaz_k),
  \quad
  \dot u_k=-ia\dot z_k,
\end{align}
where
\begin{align*}
  a=\frac{C}{2}+B(q,p)
   =\frac{C+2\tau\sum_{l=1}^n\sigma_l^{-1}I_l}{2W},
  \quad
  W=1+\tau\sum_{l=1}^n\sigma_l^{-1}|z_l|^2.
\end{align*}
In particular, $aW$ is a first integral.

For $k,j=1,\ldots,n$, define
\begin{align*}
  L_{kj}=\sigma_k z_k u_j-\sigma_j z_j u_k,
  \qquad M_{kj}=|L_{kj}|^2.
\end{align*}
Using~\eqref{eq:complexHam}, we obtain
\begin{align}\label{eq:Ldot}
    \dot L_{kj}
    &=-ia\left(\frac{1}{\sigma_k}+\frac{1}{\sigma_j}\right)
      L_{kj}
      -a^2\frac{\sigma_k^2-\sigma_j^2}
      {\sigma_k\sigma_j}z_kz_j.
\end{align}
Consequently,
\begin{align}\label{eq:Mdot}
    \dot M_{kj}
    &=2\re(\bar L_{kj}\dot L_{kj})
    =2a^2(\sigma_k^2-\sigma_j^2)
      \left(
      \frac{|z_j|^2}{\sigma_k}\re(\bar z_k u_k)
      -\frac{|z_k|^2}{\sigma_j}\re(\bar z_j u_j)
      \right).
\end{align}
In particular, $M_{kj}$ is a first integral whenever
$\sigma_k=\sigma_j$.

Next, define
\begin{align*}
  K_j=|u_j|^2+V|z_j|^2,\quad V=a^2W.
\end{align*}
Writing $V=(aW)^2/W$, we obtain
\begin{align*}
  \dot V=-a^2\dot W
  =-2\tau a^2\sum_{l=1}^n
  \frac{\re(\bar z_lu_l)}{\sigma_l^2}.
\end{align*}
Using~\eqref{eq:complexHam}, we obtain
\begin{align}\label{eq:Kdot}
  \begin{split}
    \dot K_j
    &=2\re(\bar u_j\dot u_j)
      +2V\re(\bar z_j\dot z_j)+\dot V|z_j|^2
      =\frac{2(V-a^2)}{\sigma_j}\re(\bar z_j u_j)
      +\dot V|z_j|^2\\
    &=2\tau a^2\sum_{l\neq j}\frac{1}{\sigma_l}
      \left(
      \frac{|z_l|^2}{\sigma_j}\re(\bar z_j u_j)
      -\frac{|z_j|^2}{\sigma_l}\re(\bar z_l u_l)
      \right).
  \end{split}
\end{align}

We now distinguish two cases according to the
multiplicities of the parameters $\sigma_1,\ldots,\sigma_n$.

\subsection{The case of pairwise distinct parameters}

Assume that $\sigma_1>\ldots>\sigma_n=1$.
Comparing~\eqref{eq:Mdot} and~\eqref{eq:Kdot}, we obtain
\begin{align*}
  \dot K_j=\tau\sum_{l\neq j}
  \frac{\dot M_{lj}}{\sigma_l(\sigma_j^2-\sigma_l^2)}.
\end{align*}
Consequently, the functions
\begin{align}\label{eq:quadratic}
  I_{n+j}=\frac{1}{\sigma_j}
  \left(K_j-\tau\sum_{k\neq j}
  \frac{M_{kj}}{\sigma_k(\sigma_j^2-\sigma_k^2)}\right),
  \qquad j=1,\ldots,n,
\end{align}
are quadratic first integrals of the reduced
Hamiltonian system.

To establish the functional independence of the first
integrals~\eqref{eq:linear} and~\eqref{eq:quadratic},
we evaluate their differentials at points satisfying
$q=0$ and $p_k^2+p_{n+k}^2\neq 0$ for all
$k=1,\ldots,n$. At such points, we have
\begin{align*}
  dI_k&=p_{n+k}\,dx_k-p_k\,dy_k,\\
  dI_{n+k}-\frac{C}{\sigma_k}dI_k
  &=\frac{2}{\sigma_k}
  (p_k\,dp_k+p_{n+k}\,dp_{n+k}),
  \qquad k=1,\ldots,n.
\end{align*}
These $2n$ differentials are clearly linearly independent.
By real analyticity, the functions $I_1,\ldots,I_{2n}$
are therefore functionally independent on an open dense
subset of the reduced phase space.

Let $\{\cdot,\cdot\}_{\mathbb{C}}$ denote the
complex-bilinear extension of the reduced Poisson
bracket $\{\cdot,\cdot\}_C$. In the
coordinates~\eqref{eq:complex}, the fundamental
Poisson brackets are given by
\begin{align*}
  \{z_k,z_j\}_{\mathbb{C}}&=\{z_k,\bar z_j\}_{\mathbb{C}}=0, \quad \{z_k,u_j\}_{\mathbb{C}}=0,\quad
  \{u_k,u_j\}_{\mathbb{C}}=\{u_k,\bar u_j\}_{\mathbb{C}}=0,\quad \{z_k,\bar u_j\}_{\mathbb{C}}=2\delta_{kj}.  
\end{align*}
Since $I_k=\im(\bar z_k u_k)$, we have
\begin{align*}
  \{z_j,I_k\}_{\mathbb{C}}=i\delta_{kj}z_j,\qquad
  \{u_j,I_k\}_{\mathbb{C}}=i\delta_{kj}u_j.
\end{align*}
Hence, the Hamiltonian flow of $I_k$ generates simultaneous rotations of $z_k$ and $u_k$.

The functions $I_j$, $K_j$ and $M_{lj}$ are invariant
under these rotations. Consequently,
\begin{align*}
  \{I_k,I_j\}_{\mathbb{C}}
  =\{I_k,I_{n+j}\}_{\mathbb{C}}=0,
  \qquad k,j=1,\ldots,n.
\end{align*}

To prove the involutivity of the quadratic first integrals, we first establish several auxiliary Poisson bracket identities.

Since $|u_i|^2$ and $|z_i|^2$ commute with $aW$, we have
\begin{align*}
  \{|u_i|^2,V\}_{\mathbb{C}}
  &=-a^2\{|u_i|^2,W\}_{\mathbb{C}}
  =\frac{4\tau a^2}{\sigma_i}\re(\bar z_i u_i),\quad
  \{|z_i|^2,V\}_{\mathbb{C}}=0.
\end{align*}
Thus, for $i\neq j$, using~\eqref{eq:Mdot}, we obtain
\begin{align}\label{eq:Kbrackets}
  \begin{split}
    \{K_i,K_j\}_{\mathbb{C}}
    &=|z_j|^2\{|u_i|^2,V\}_{\mathbb{C}}
      -|z_i|^2\{|u_j|^2,V\}_{\mathbb{C}}\\
    &=4\tau a^2\left(
      \frac{|z_j|^2}{\sigma_i}\re(\bar z_i u_i)
      -\frac{|z_i|^2}{\sigma_j}\re(\bar z_j u_j)
      \right)
    =\frac{2\tau}{\sigma_i^2-\sigma_j^2}\dot M_{ij}.
  \end{split}
\end{align}
Furthermore, we have
\begin{align*}
  \{aW,L_{kj}\}_{\mathbb{C}}
  &=-i\tau\left(\frac{1}{\sigma_k} +\frac{1}{\sigma_j}\right)L_{kj},\quad
  \{W,L_{kj}\}_{\mathbb{C}} 
  =2\tau\frac{\sigma_k^2-\sigma_j^2}{\sigma_k\sigma_j}z_kz_j.
\end{align*}
Hence, using~\eqref{eq:Ldot}, we obtain
\begin{align*}
  \{V,L_{kj}\}_{\mathbb{C}}
  &=2a\{aW,L_{kj}\}_{\mathbb{C}}
    -a^2\{W,L_{kj}\}_{\mathbb{C}}=2\tau\dot L_{kj}.
\end{align*}
Consequently,
\begin{align*}
  \{K_i,L_{kj}\}_{\mathbb{C}}
  &=2(\delta_{ij}\sigma_j-\delta_{ik}\sigma_k)u_ku_j
  +2V(\delta_{ij}\sigma_k-\delta_{ik}\sigma_j)z_kz_j
  +2\tau|z_i|^2\dot L_{kj}.
\end{align*}
Since   $\{K_i,M_{kj}\}_{\mathbb{C}} =2\re(\bar L_{kj}\{K_i,L_{kj}\}_{\mathbb{C}})$,
it follows that
\begin{align}\label{eq:KLbrackets}
  \begin{split}
    \{K_i,M_{kj}\}_{\mathbb{C}}
    &=4(\delta_{ij}\sigma_j-\delta_{ik}\sigma_k)
      \re(\bar L_{kj}u_ku_j)\\
    &\phantom{=}+4V(\delta_{ij}\sigma_k-\delta_{ik}\sigma_j)
      \re(\bar L_{kj}z_kz_j)+2\tau|z_i|^2\dot M_{kj}.
  \end{split}
\end{align}
In particular, for pairwise distinct indices $i,j,k$,
\begin{align}\label{eq:KLbrackets_dist}
  \{K_i,M_{kj}\}_{\mathbb{C}} =2\tau|z_i|^2\dot M_{kj}.
\end{align}

Finally, since $\{L_{ki},L_{mj}\}_{\mathbb{C}}=0$, we have
\begin{align*}
  \{M_{ki},M_{mj}\}_{\mathbb{C}} =2\re\left(\bar L_{ki}L_{mj}\{L_{ki},\bar L_{mj}\}_{\mathbb{C}}\right).
\end{align*}
This bracket vanishes whenever the index sets $\{k,i\}$ and $\{m,j\}$ are disjoint or coincide. Since $M_{ki}=M_{ik}$, it suffices to consider
$\{M_{ki},M_{kj}\}_{\mathbb{C}}$ for pairwise distinct indices $i,j,k$. A direct computation yields
\begin{align}\label{eq:MMbrackets}
  \{M_{ki},M_{kj}\}_{\mathbb{C}}
  =4\sigma_k\re\left(\bar L_{ki}L_{kj} (\sigma_i z_i\bar u_j-\sigma_j\bar z_j u_i) \right).
\end{align}
Permuting the indices and using the identities
\begin{align*}
  \sigma_i z_i L_{kj}-\sigma_k z_k L_{ij}=\sigma_j z_j L_{ki},\quad
  u_i L_{kj}-u_k L_{ij}=u_j L_{ki},
\end{align*}
we obtain
\begin{align*}
  \left\{M_{ki}, \frac{M_{kj}}{\sigma_k} +\frac{M_{ij}}{\sigma_i}\right\}_{\mathbb{C}}
  &=4\sigma_j\re\left(M_{ki}(z_j\bar u_j-\bar z_j u_j)\right)=0.
\end{align*}
Hence, for pairwise distinct indices $i,j,k$,
\begin{align}\label{eq:Lbrackets}
  \frac{1}{\sigma_k}\{M_{ki},M_{kj}\}_{\mathbb{C}}
  =-\frac{1}{\sigma_i}\{M_{ki},M_{ij}\}_{\mathbb{C}}.
\end{align}

For convenience, set
\begin{align*}
  G_j=\sum_{k\neq j}
  \frac{M_{kj}}{\sigma_k(\sigma_j^2-\sigma_k^2)},
  \quad
  N_{ij}=\frac{M_{ij}}{\sigma_i\sigma_j}.
\end{align*}
Then the first integrals~\eqref{eq:quadratic} take the form
$I_{n+j}=\sigma_j^{-1}(K_j-\tau G_j)$.

To establish their involutivity, we first show that
$\{G_i,G_j\}_{\mathbb{C}}=0$.
In terms of the functions $N_{ij}$,
relation~\eqref{eq:Lbrackets} becomes
  $\{N_{ki},N_{kj}+N_{ij}\}_{\mathbb{C}}=0$
for pairwise distinct indices $i,j,k$.
Moreover,
\begin{align*}
  G_j=\sigma_j\sum_{k\neq j}\frac{N_{kj}}{\sigma_j^2-\sigma_k^2}.
\end{align*}
Using the above bracket identity and the vanishing
of brackets corresponding to disjoint index sets,
we obtain, for $i\neq j$,
\begin{align*}
  \frac{\{G_i,G_j\}_{\mathbb{C}}}{\sigma_i\sigma_j}
  &=\sum_{k\neq i,j}\{N_{ki},N_{kj}\}_{\mathbb{C}}
  \left(
    \frac{1}{(\sigma_i^2-\sigma_k^2)(\sigma_j^2-\sigma_k^2)}
    -\frac{1}{(\sigma_i^2-\sigma_k^2)(\sigma_j^2-\sigma_i^2)}
    -\frac{1}{(\sigma_i^2-\sigma_j^2)(\sigma_j^2-\sigma_k^2)}
  \right)=0.
\end{align*}

Next, combining~\eqref{eq:KLbrackets}
and~\eqref{eq:Mdot}, we obtain
\begin{align*}
  \frac{\{K_i,M_{ij}\}_{\mathbb{C}}}{\sigma_i}
  +\frac{\{K_j,M_{ij}\}_{\mathbb{C}}}{\sigma_j}
  &=-2W\dot M_{ij} +2\tau\left(\frac{|z_i|^2}{\sigma_i}+\frac{|z_j|^2}{\sigma_j}\right)\dot M_{ij}
  =-2\left(1+\tau\sum_{k\neq i,j}\frac{|z_k|^2}{\sigma_k}\right)\dot M_{ij}.
\end{align*}
Furthermore, for pairwise distinct indices $i,j,k$, equation~\eqref{eq:Mdot} yields
\begin{align*}
  \frac{|z_i|^2\dot M_{kj}}{\sigma_j^2-\sigma_k^2}
  -\frac{|z_j|^2\dot M_{ki}}{\sigma_i^2-\sigma_k^2}
  =-\frac{|z_k|^2\dot M_{ij}}{\sigma_i^2-\sigma_j^2}.
\end{align*}
Thus, using~\eqref{eq:KLbrackets_dist}, we have
\begin{align*}
  &\{K_i,G_j\}_{\mathbb{C}}-\{K_j,G_i\}_{\mathbb{C}}\\
  &=-\frac{1}{\sigma_i^2-\sigma_j^2}
    \left(\frac{\{K_i,M_{ij}\}_{\mathbb{C}}}{\sigma_i}
    +\frac{\{K_j,M_{ij}\}_{\mathbb{C}}}{\sigma_j}\right)+2\tau\sum_{k\neq i,j}\frac{1}{\sigma_k}
    \left(\frac{|z_i|^2\dot M_{kj}}{\sigma_j^2-\sigma_k^2}
    -\frac{|z_j|^2\dot M_{ki}}{\sigma_i^2-\sigma_k^2}\right)\\
  &=\frac{2\dot M_{ij}}{\sigma_i^2-\sigma_j^2}.
\end{align*}
Consequently, by~\eqref{eq:Kbrackets},
  $\tau\left(\{K_i,G_j\}_{\mathbb{C}}-\{K_j,G_i\}_{\mathbb{C}}\right)=\{K_i,K_j\}_{\mathbb{C}}$.
The preceding identities imply
\begin{align*}
  \sigma_i\sigma_j
  \{I_{n+i},I_{n+j}\}_{\mathbb{C}}
  =\{K_i,K_j\}_{\mathbb{C}}-\tau\left(\{K_i,G_j\}_{\mathbb{C}}
    -\{K_j,G_i\}_{\mathbb{C}}\right)+\tau^2\{G_i,G_j\}_{\mathbb{C}}=0.
\end{align*}

Hence, the first integrals~\eqref{eq:linear} and~\eqref{eq:quadratic} generate a Poisson-commutative algebra $\mathcal{F}$ satisfying
$\ddim\,\mathcal{F}=\dind\,\mathcal{F}=2n$.
Thus, the reduced Hamiltonian system is Liouville integrable in the case of pairwise distinct parameters.

\subsection{The case of parameters with multiplicities}

We now consider the general case in which the parameters $\sigma_1,\ldots,\sigma_n$ are not necessarily distinct. Let $\rho_1>\cdots>\rho_r=1$ be their distinct values, with multiplicities $n_1,\ldots,n_r$, respectively. For each $\alpha=1,\ldots,r$, let
\begin{align*}
  J_\alpha=\{j_{\alpha,1},\ldots,j_{\alpha,n_\alpha}\}
  =\{j\mid \sigma_j=\rho_\alpha\},
\end{align*}
where $j_{\alpha,1}<\cdots<j_{\alpha,n_\alpha}$. Clearly, $n_1+\cdots+n_r=n$.

By~\eqref{eq:Mdot}, the functions $M_{kj}$ are first integrals whenever $k,j\in J_\alpha$ for some $\alpha=1,\ldots,r$.
Consequently, the functions 
\begin{align}\label{eq:quadratic2}
  I_{\alpha,s} =\sum_{1\leq k<l\leq s}
  M_{j_{\alpha,k}j_{\alpha,l}}, \quad s=2,\ldots,n_\alpha,\quad
  \alpha=1,\ldots,r,
\end{align}
are also first integrals. In this way, we obtain $\sum_{\alpha=1}^r(n_\alpha-1)=n-r$ quadratic first integrals.

To construct the remaining $r$ quadratic first integrals, we consider the sum of $\dot K_j$ over each block $J_\alpha$. By~\eqref{eq:Kdot}, the terms involving pairs of indices within the same block cancel by antisymmetry. Hence, using~\eqref{eq:Mdot}, we obtain
\begin{align*}
  \sum_{j\in J_\alpha}\dot K_j =\tau\sum_{\substack{j\in J_\alpha\\
    k\notin J_\alpha}} \frac{\dot M_{kj}}{\sigma_k(\rho_\alpha^2-\sigma_k^2)}.
\end{align*}
Therefore, the functions
\begin{align}\label{eq:quadratic3}
  I_{n+\alpha}=\frac{1}{\rho_\alpha}
  \sum_{j\in J_\alpha}
  \left(K_j-\tau\sum_{k\notin J_\alpha}
  \frac{M_{kj}}{\sigma_k(\rho_\alpha^2-\sigma_k^2)}
  \right),
  \qquad \alpha=1,\ldots,r,
\end{align}
are quadratic first integrals.

Together with the linear first integrals~\eqref{eq:linear},
we thus obtain a family of $2n$ first integrals.

To establish the functional independence of the obtained first integrals, we evaluate their differentials at the point given by
\begin{align*}
  x_j=0,\quad p_j=\frac{C}{2}y_j,\quad p_{n+j}=1,
  \quad \text{where}\quad
  y_{j_{\alpha,s}}=
  \begin{cases}
    \rho_\alpha^{-1}, & s=1,\\
    0, & s=2,\ldots,n_\alpha,
  \end{cases}
\end{align*}
for $j=1,\ldots,n$ and $\alpha=1,\ldots,r$.

At this point, $u_j=i$ and $I_j=0$ for all $j=1,\ldots,n$. Moreover,
$\partial V/\partial p_{n+j}=0$. 
A direct computation yields
\begin{align*}
  \frac{\partial I_j}{\partial x_k}
  &=\delta_{jk},&
  \frac{\partial I_j}{\partial p_{n+k}}&=0,\\
  \frac{\partial I_{\alpha,s}}
  {\partial p_{n+j_{\beta,t}}}
  &=
  \begin{cases}
    2, & \alpha=\beta,\quad 2\leq t\leq s,\\
    0, & \text{otherwise},
  \end{cases}&
  \frac{\partial I_{n+\alpha}}
  {\partial p_{n+j_{\beta,1}}}
  &=\frac{2}{\rho_\alpha}\delta_{\alpha\beta}.
\end{align*}
Hence, ordering the first integrals as $I_j$, $I_{\alpha,s}$, $I_{n+\alpha}$ and the corresponding variables as $x_j$, $p_{n+j_{\alpha,s}}$ ($s\geq2$),
$p_{n+j_{\alpha,1}}$, the resulting $2n\times 2n$ Jacobian minor is lower triangular, with determinant  $\frac{2^n}{\rho_1\cdots\rho_r}\neq0$.

By real analyticity, the obtained $2n$ first integrals
are therefore functionally independent on an open dense
subset of the reduced phase space.

It remains to prove that the obtained first integrals are in involution.
As shown in the preceding subsection, the functions $I_j$, $K_j$ and $M_{kj}$ are invariant under the Hamiltonian flows generated by the linear first integrals~\eqref{eq:linear}, regardless of the multiplicities of the parameters. Hence, the linear first integrals Poisson-commute with all the constructed first integrals. 

The first integrals~\eqref{eq:quadratic2} corresponding to different blocks clearly Poisson-commute, since they depend on disjoint sets of variables.

For a fixed block $J_\alpha$ and $s<t$, relation~\eqref{eq:Lbrackets} yields
\begin{align*}
  \{I_{\alpha,s},I_{\alpha,t}\}_{\mathbb{C}}
  =\sum_{1\leq i<j\leq s}\sum_{l=s+1}^{t}
  \left\{M_{j_{\alpha,i}j_{\alpha,j}},
  M_{j_{\alpha,i}j_{\alpha,l}}
  +M_{j_{\alpha,j}j_{\alpha,l}}\right\}_{\mathbb{C}}
  =0,
\end{align*}
since all the parameters corresponding to indices
in $J_\alpha$ are equal.
Thus, the first integrals~\eqref{eq:quadratic2}
are in involution.

To prove the involutivity of the first integrals~\eqref{eq:quadratic3}, we consider the limit of the first integrals constructed in the case of pairwise distinct parameters, keeping the index sets $J_\alpha$ fixed.

For pairwise distinct $\sigma_1,\ldots,\sigma_n$, the symmetry $M_{kj}=M_{jk}$ implies 
\begin{align*}
  \sum_{j\in J_\alpha}I_{n+j}
  &=\sum_{j\in J_\alpha}\frac{K_j}{\sigma_j}-\tau\sum_{\substack{j\in J_\alpha\\
    k\notin J_\alpha}}
  \frac{M_{kj}}
  {\sigma_j\sigma_k(\sigma_j^2-\sigma_k^2)}.
\end{align*}
The right-hand side extends smoothly to the parameter values $\sigma_j=\rho_\alpha$ for $j\in J_\alpha$, $\alpha=1,\ldots,r$.
At these parameter values, it coincides with the first integral $I_{n+\alpha}$ defined in~\eqref{eq:quadratic3}. Since the Poisson structure is independent of the parameters $\sigma_j$, continuity of the Poisson bracket yields  
$\{I_{n+\alpha},I_{n+\beta}\}_{\mathbb{C}}=0$, $\alpha,\beta=1,\ldots,r$.

Finally, we show that
 $ \{M_{kl},I_{n+\beta}\}_{\mathbb{C}}=0$
whenever $k,l\in J_\alpha$, for any
$\alpha,\beta=1,\ldots,r$.

Since $\dot M_{kl}=0$, relation~\eqref{eq:KLbrackets_dist} implies
  $\{K_j,M_{kl}\}_{\mathbb{C}}=0$, $j\notin\{k,l\}$.
Moreover, by~\eqref{eq:KLbrackets} and the equality
$\sigma_k=\sigma_l$, we have $\{K_k+K_l,M_{kl}\}_{\mathbb{C}}=0$.
Consequently,  $\sum_{j\in J_\beta}\{K_j, M_{kl}\}_{\mathbb{C}}=0$.

On the other hand, relation~\eqref{eq:Lbrackets} and the equality $\sigma_k=\sigma_l$ yield
  $\{M_{kl},M_{km}+M_{lm}\}_{\mathbb{C}}=0$, $m\notin\{k,l\}$.
Since $k$ and $l$ belong to the same block, the terms involving $M_{km}$ and $M_{lm}$ in~\eqref{eq:quadratic3} either both occur with equal coefficients or neither of them occurs. Together with the vanishing of brackets corresponding to disjoint index sets, this gives
\begin{align*}
  \sum_{\substack{j\in J_\beta\\ m\notin J_\beta}}
  \frac{\{M_{kl},M_{mj}\}_{\mathbb{C}}}
  {\sigma_m(\rho_\beta^2-\sigma_m^2)}=0.
\end{align*}
Therefore,
$\{M_{kl},I_{n+\beta}\}_{\mathbb{C}}=0$,
and hence  $\{I_{\alpha,s},I_{n+\beta}\}_{\mathbb{C}}=0$.

Hence, the first integrals~\eqref{eq:linear}, \eqref{eq:quadratic2} and~\eqref{eq:quadratic3} generate a Poisson-commutative algebra $\mathcal{F}$ satisfying $\ddim\,\mathcal{F}=\dind\,\mathcal{F}=2n$.
Thus, the reduced Hamiltonian system is Liouville integrable for arbitrary multiplicities of the parameters $\sigma_1,\ldots,\sigma_n$.

\section{Liouville integrability and superintegrability}

We are now in a position to formulate our main result.

\begin{theorem}
The sub-Riemannian LR geodesic flow on the Heisenberg group $H_{2n+1}$ is Liouville integrable for arbitrary admissible values of the parameters
$\sigma_1,\ldots,\sigma_n$ and $\tau$. Moreover, it admits a complete family of first integrals in involution that are polynomial of degree at most two in the momenta.
\end{theorem}

\begin{proof}
By the preceding results, for every fixed value $C$ of the momentum $\lambda_{2n+1}$, the reduced Hamiltonian system admits $2n$ functionally independent first integrals in involution, irrespective of the multiplicities of the parameters $\sigma_j$.

Lifting these integrals to the original phase space and adjoining the first integral $\lambda_{2n+1}$, we obtain $2n+1$ first integrals in involution. Their functional independence follows from the functional independence of the reduced integrals on the level sets $\lambda_{2n+1}=C$.

Since the reduced first integrals are polynomial of degree at most two in $(p,C)$, and the change of momenta~\eqref{eq:l2p} is linear in the original
momenta, the lifted first integrals are also polynomial of degree at most two in the momenta. 
\end{proof}

\begin{remark}
In the case of the standard metric, i.e., $\sigma_1=\cdots=\sigma_n=\tau=1$, our result is closely related to the noncommutative integrability established in~\cite{PS1}.
After lifting to the original phase space, our linear first integrals coincide with those introduced therein, while their quadratic first integrals $P_k^2+Q_k^2$, $k=1,\ldots,n-1$, correspond to our first integrals $M_{1,k+1}$.

For $n\geq3$, these quadratic first integrals are not in involution, and their Poisson brackets give rise to cubic first integrals. The complete noncommutative algebra constructed in~\cite{PS1} for the reduced Hamiltonian system has differential dimension $3n-2$ and differential index $n+2$.

In contrast, by considering all quadratic first integrals $M_{kj}$ and taking the partial sums $\sum_{1\leq k<j\leq s}M_{kj}$, $s=2,\ldots,n$, we obtain a complete commutative family of first
integrals without introducing integrals of higher degree in the momenta.

Thus, besides extending the integrability result to arbitrary admissible metrics, our approach provides an explicit complete family of first integrals in involution for the standard metric as well.
\end{remark}

\begin{remark}
Note that, by the symmetry $M_{kj}=M_{jk}$,
  $\sum_{j=1}^n I_{n+j}=\sum_{j=1}^n \sigma_j^{-1}K_j$.
Setting $\tilde{I}=\sum_{j=1}^n\sigma_j^{-1}I_j$,
a direct computation yields
\begin{align*}
  2H_C=\sum_{j=1}^n I_{n+j}-C\tilde{I}-\tau \tilde{I}^2.
\end{align*}
In particular, the Hamiltonian belongs to the algebra
generated by the first integrals~\eqref{eq:linear}
and~\eqref{eq:quadratic}.
\end{remark}

\begin{corollary}
Let $h$ be the number of distinct parameters whose multiplicities are at least three. Then the reduced Hamiltonian system admits at least $2n+h$ functionally independent first integrals, while the original Hamiltonian system admits at least $2n+1+h$ functionally independent first integrals,
all polynomial of degree at most two in the momenta. In particular, if $h\geq1$, both systems are superintegrable.
\end{corollary}

\begin{proof}
Let $\mathcal{A}=\{\alpha\mid n_\alpha\geq3\}$.
For each $\alpha\in\mathcal{A}$, consider the
additional quadratic first integral
\begin{align*}
  Q_\alpha=M_{j_{\alpha,1}j_{\alpha,3}}.
\end{align*}
Setting $k=j_{\alpha,1}$, $i=j_{\alpha,2}$ and
$j=j_{\alpha,3}$, we have $I_{\alpha,2}=M_{ki}$.
Since $\sigma_k=\sigma_i=\sigma_j=\rho_\alpha$, relation~\eqref{eq:MMbrackets} yields
\begin{align*}
  \{I_{\alpha,2},Q_\alpha\}_{\mathbb{C}}
  =4\rho_\alpha^2\re\left(
    \bar L_{ki}L_{kj}
    (z_i\bar u_j-\bar z_j u_i)
  \right).
\end{align*}
At the point given by $z_k=z_i=1$, $z_j=0$, $u_k=0$, $u_i=u_j=1$,
with all the remaining complex coordinates equal to zero, this bracket equals $4\rho_\alpha^4$. Hence, it does not vanish identically.

Moreover, for distinct $\alpha,\beta\in\mathcal{A}$, 
$\{I_{\alpha,2},Q_\beta\}_{\mathbb{C}}=0$,
since the corresponding functions depend on disjoint sets of variables.

Let $F_1,\ldots,F_{2n}$ denote the first
integrals~\eqref{eq:linear}, \eqref{eq:quadratic2}
and~\eqref{eq:quadratic3}.
By real analyticity, there exists an open dense subset of the reduced phase space on which $dF_1,\ldots,dF_{2n}$ are linearly independent and
$\{I_{\alpha,2},Q_\alpha\}_{\mathbb{C}}\neq0$, $\alpha\in\mathcal{A}$.

Suppose that at a point of this subset
\begin{align*}
  \sum_{l=1}^{2n}c_l\,dF_l+
  \sum_{\alpha\in\mathcal{A}}b_\alpha\,dQ_\alpha=0.
\end{align*}
Since the functions $F_l$ are in involution, pairing this relation with $dI_{\beta,2}$ via the Poisson tensor yields $b_\beta\{I_{\beta,2},Q_\beta\}_{\mathbb{C}}=0$, $\beta\in\mathcal{A}$.
It follows that $b_\beta=0$ for all $\beta\in\mathcal{A}$, and consequently
$c_l=0$ for all $l=1,\ldots,2n$.

Thus, the first integrals $F_l$ and $Q_\alpha$ are functionally independent on an open dense subset of the reduced phase space. Lifting these integrals to the original phase space and adjoining $\lambda_{2n+1}$, we obtain
$2n+1+h$ functionally independent first integrals of the original Hamiltonian system.
\end{proof}

\iffalse
\begin{example}
Consider the Heisenberg group $H_9$ with metric
parameters $\sigma_1=\sigma>1$, $\sigma_2=\sigma_3=\sigma_4=1.$

In this case, we have two index sets
$J_1=\{1\}$ and $J_2=\{2,3,4\}$.
In addition to the four linear first
integrals~\eqref{eq:linear}, the construction
described above yields the following four quadratic
first integrals:
\begin{align*}
  I_{2,2}&=M_{23},\\
  I_{2,3}&=M_{23}+M_{24}+M_{34},\\
  I_5&=\frac{1}{\sigma}
  \left(K_1-\frac{\tau}{\sigma^2-1}
  (M_{12}+M_{13}+M_{14})\right),\\
  I_6&=K_2+K_3+K_4+
  \frac{\tau}{\sigma(\sigma^2-1)}
  (M_{12}+M_{13}+M_{14}).
\end{align*}
These eight first integrals are functionally
independent and in involution.
Moreover, the quadratic first integral
$Q=M_{24}$ is functionally independent of them
on an open dense subset of the reduced phase space.
Thus, the reduced Hamiltonian system admits at least
nine functionally independent first integrals,
while the original Hamiltonian system admits at least
ten, all polynomial of degree at most two in the
momenta.

This is the lowest-dimensional example with
non-equal parameters $\sigma_j$ for which the above
construction establishes superintegrability.
\end{example}
\fi

\vspace{2em}

\par\textbf{Funding}
This research  is partially supported by the Ministry of  Science, Technological Development and Innovation, Republic of Serbia, through the project 451-03-33/2026-03/200104.

\end{document}